\documentclass[10pt,reqno]{amsart}
\usepackage[T1]{fontenc}
\usepackage[utf8]{inputenc}
\usepackage{amsmath,amssymb,amsthm,enumitem,booktabs,hyperref}
\hypersetup{colorlinks=true,linkcolor=blue,citecolor=blue,urlcolor=blue}
\newtheorem{theorem}{Theorem}[section]
\newtheorem{lemma}[theorem]{Lemma}

\newtheorem{corollary}[theorem]{Corollary}
\newtheorem{problem}{Problem}
\theoremstyle{remark}

\newcommand{\N}{\mathbb{N}}
\newcommand{\F}{\mathbb{F}}

\DeclareMathOperator{\GL}{GL}
\DeclareMathOperator{\ord}{ord}

\DeclareMathOperator{\dens}{dens}
\newcommand{\UN}{\mathcal U_{\mathrm{nil}}}
\newcommand{\US}{\mathcal U_{\mathrm{sup}}}
\newcommand{\cyc}[1]{\langle #1\rangle}
\title[An arithmetic refinement of the Kegel--Wielandt theorem]{An arithmetic refinement of the Kegel--Wielandt theorem}
\author[K. Hu]{Kan Hu$^{*}$}
\address{K. Hu,
\newline\indent
Department of Mathematics, Zhejiang Ocean University,\newline Zhoushan, Zhejiang 316022, P.R. China}
\email{hukan@zjou.edu.cn}
\thanks{This work was supported by National Natural Science Foundation of China (12471332).
\newline\indent
$^{\ast}$ Corresponding author e-mail: hukan@zjou.edu.cn}
\begin{document}
\begin{abstract}
By the Kegel--Wielandt theorem, the product of two finite nilpotent subgroups is solvable. We determine precisely the pairs of positive integers $m,n$ for which every product of two nilpotent subgroups of orders $m$ and $n$ is nilpotent or supersolvable. The nilpotence criterion is expressed in terms of multiplicative orders modulo primes, whereas the supersolvability criterion involves two kinds of irreducible actions: cyclic actions of prime-power order and nonabelian actions of groups of order $q^3$ in dimension $q$. Every excluded pair admits an exact factorization witnessing failure of the relevant property. We further show that the universally nilpotent pairs have rectangular density zero, while the universally supersolvable pairs have positive density given by a convergent series, with a certified enclosure $0.75990<D<0.76045$.
\end{abstract}
\maketitle

\section{Introduction}
All groups considered are finite. A group $G$ is said to be a \emph{product} of two subgroups $A$ and $B$ if $G=AB$. In this case we also say that $G$ admits a factorization with factors $A$ and $B$. In particular, if $A\cap B=1$, then the factorization is called \emph{exact}.

One of the classical problems concerning factorizations of finite groups is to determine the structure of $G$ from that of the factors $A$ and $B$, as first posed by Ore~\cite{Ore1937}. For instance, It\^o proved that the product of two abelian groups is metabelian~\cite{Ito1955}. If both factors are cyclic, then the group is supersolvable, a result due to Douglas~\cite{Douglas1961}. The best-known result in this direction is the theorem of Kegel and Wielandt: 
if both $A$ and $B$ are nilpotent, then $G$ is solvable~\cite{Kegel1961,Wielandt1958}. More results on dinilpotent groups can be found in \cite{CS1998,Pennington1973,RS2000,Stonehewer1993}. For a systematic 
account of products of groups, the interested reader is referred to~\cite{AFG1992,Kazarin2020}.

Neither nilpotence nor supersolvability follows in general from the hypothesis that both factors are nilpotent. For instance, $S_3$ is the product of subgroups of orders $3$ and $2$; it is supersolvable but not nilpotent. The product of the normal Klein four-subgroup of $A_4$ and a subgroup of order $3$ is $A_4$, which is not supersolvable. On the other hand, if both factor orders are powers of the same prime, then $G$ is nilpotent. These examples suggest that the orders of the factors themselves may impose additional restrictions on the structure of the product.

Let $m,n$ be positive integers. A group $G$ is called \emph{$(m,n)$-dinilpotent} if it contains two nilpotent subgroups $A$ and $B$ of orders $m$ and $n$, respectively, such that $G=AB$. For a group-theoretic property $P$, we say that $(m,n)$ is \emph{universally $P$} (with respect to nilpotent factors) if every $(m,n)$-dinilpotent group has the property $P$. By the Kegel--Wielandt theorem every pair is universally solvable. The following problem arises naturally.
\begin{problem}\label{prob:general}
For a group-theoretic property $P$, determine all pairs $(m,n)$ such that every $(m,n)$-dinilpotent group has the property $P$.
\end{problem}
In the present paper we solve this problem for nilpotence and supersolvability. Write $\UN$ and $\US$ for the sets of universally nilpotent and universally supersolvable pairs, respectively. Both sets are symmetric, and $\UN\subseteq\US$.

For a prime $p$ and a positive integer $m$, let $v_p(m)$ denote the exponent of $p$ in $m$ and put $m_p=p^{v_p(m)}$. Define
\begin{equation}\label{Fdef}
 \Phi(m)=\prod_{p\mid m}\prod_{i=1}^{v_p(m)}(p^i-1),\qquad \Phi(1)=1.
\end{equation}
For distinct primes $p,q$ and $j\geq1$, denote by $\ord_{q^j}(p)$ the multiplicative order of $p$ modulo $q^j$. The relevance of this number to our problem is that it is the dimension of a faithful irreducible representation of $C_{q^j}$ over $\F_p$ (see Lemma~\ref{cyclicmodule}).

Our first main result determines $\UN$ completely.
\begin{theorem}\label{nilmain}
Let $m,n$ be positive integers. Every $(m,n)$-dinilpotent group is nilpotent if and only if
\begin{equation}\label{gcdcrit}
 \gcd(n,\Phi(m))=\gcd(m,\Phi(n))=1.
\end{equation}
\end{theorem}
It is easily seen that \eqref{gcdcrit} is equivalent to the following two conditions:
\begin{align}
 \ord_q(p)&>v_p(m)&&\text{for all distinct primes }p\mid m,\ q\mid n;\label{N1}\\
 \ord_q(p)&>v_p(n)&&\text{for all distinct primes }p\mid n,\ q\mid m.\label{N2}
\end{align}
The main point in proving sufficiency is that the rank associated with one factor, rather than the $p$-part of the order of the whole group, controls the action of an element in the other factor.

For supersolvability, nontrivial actions of dimension one are allowed. The following theorem shows that there are precisely two kinds of obstructions.
\begin{theorem}\label{supermain}
Let $m,n$ be positive integers. Every $(m,n)$-dinilpotent group is supersolvable if and only if neither of the following two conditions holds for $(s,t)=(m,n)$ or $(n,m)$, where $p,q$ are distinct primes:
\begin{align}
 &q^j\mid t,\quad 1<\ord_{q^j}(p)\leq v_p(s)
       \quad\text{for some }j\geq1;\tag{C}\label{C}\\
 &q\mid p-1,\quad p^q\mid s,\quad q^3\mid t.\tag{N}\label{N}
\end{align}
\end{theorem}
Condition \eqref{C} describes cyclic irreducible actions in dimension greater than one, whereas \eqref{N} arises from nonabelian irreducible actions, even when the $q$th roots of unity belong to $\F_p$. For example, $(17^2,8)$ satisfies all the cyclic tests: $17\equiv1\pmod8$ and $\ord_{17}(2)=8>3$. However, condition \eqref{N} holds with $p=17$ and $q=2$. In this case the obstruction is an irreducible action of the dihedral group of order eight.

The necessity proofs construct exact factorizations at the prescribed orders, so both results remain valid on restricting to exact products. Moreover, for abelian factors the criterion in Theorem~\ref{nilmain} is unchanged, and condition \eqref{N} can be omitted from Theorem~\ref{supermain}. As a supplementary arithmetic question we determine the rectangular densities of $\UN$ and $\US$ in Section~\ref{densitysection}.

\section{Preliminaries and proof of Theorem~\ref{nilmain}}\label{nilsection}\label{prelim}
We denote a cyclic group of order $m$ by $C_m$, and an elementary abelian group of order $p^d$ by $C_p^d$. We shall often identify the latter with the additive group of a $d$-dimensional vector space over $\F_p$. Recall that in a finite solvable group every chief factor $V=L/K$ is elementary abelian, and conjugation makes $V$ an irreducible $\F_pG$-module. A solvable group is nilpotent if and only if all its chief factors are central, and supersolvable if and only if all its chief factors have prime order. We use these standard facts (see \cite{DH1992,Huppert2025}) without further comment.

Suppose $G=AB$ and $K\lhd G$. Put $\bar G=G/K$, $\bar A=AK/K$ and $\bar B=BK/K$. Then $\bar G=\bar A\bar B$, and the product formula gives $[\bar G:\bar B]\mid |\bar A|\mid |A|$. The images of nilpotent factors are again nilpotent.

Let $p$ and $q$ be distinct primes. Counting ordered bases in $\F_p^a$ gives
\begin{equation}\label{GLorder}
 |\GL_a(p)|=(p^a-1)(p^a-p)\cdots(p^a-p^{a-1})
 =p^{a(a-1)/2}\prod_{i=1}^a(p^i-1).
\end{equation}
It follows that $q\mid |\GL_a(p)|$ if and only if $\ord_q(p)\leq a$. This will be used in both structural proofs. To deal with supersolvability we also need the following more precise version for elements of prime-power order.
\begin{lemma}\label{cyclicmodule}
Let $p,q$ be distinct primes and $j\geq1$, and put $d=\ord_{q^j}(p)$.
\begin{enumerate}[label=\rm(\alph*)]
\item Every faithful irreducible $\F_pC_{q^j}$-module has dimension $d$, and such a module exists.
\item If $x\in\GL_a(p)$ has an eigenvalue $u$ of order $q^j$, then $d\leq a$. If $u\notin\F_p$, then $d>1$.
\end{enumerate}
\end{lemma}
\begin{proof}
By the definition of $d$, there is an element $u$ of order $q^j$ in $\F_{p^d}^{\times}$, and $\F_p(u)=\F_{p^d}$. Indeed, if $[\F_p(u):\F_p]=e$, then $q^j\mid p^e-1$, giving $d\leq e\leq d$. Multiplication by $u$ defines a faithful action of $C_{q^j}$ on $(\F_{p^d},+)$. Any invariant subspace is stable under multiplication by $\F_p[u]=\F_{p^d}$, and hence is either zero or the whole space.

Conversely, an irreducible module of $C_{q^j}=\langle x\rangle$ is of the form $\F_p[X]/(f)$, where $f$ is an irreducible divisor of $X^{q^j}-1$ and $x$ acts as multiplication by the class $u$ of $X$. Faithfulness implies that $u$ has order $q^j$, and the same degree argument gives $\deg f=d$. This proves (a). In (b), the minimal polynomial of $u$ has degree $d$ and divides the characteristic polynomial of $x$. The last assertion is immediate.
\end{proof}
Recall also that an element of order prime to $p$ is semisimple over $\F_p$, since its minimal polynomial divides a polynomial $X^r-1$ with $p\nmid r$.

\begin{lemma}\label{fixed}
Let $H\leq\GL(V)$ be a faithful irreducible linear group over $\F_p$.
\begin{enumerate}[label=\rm(\alph*)]
\item For every nontrivial normal subgroup $R$ of $H$, $C_V(R)=0$.
\item $H$ contains no nontrivial normal $p$-subgroup.
\end{enumerate}
\end{lemma}
\begin{proof}
(a) Since $R$ is normal in $H$, the fixed subspace $C_V(R)$ is invariant under $H$. By irreducibility it is either $0$ or $V$. The latter would mean that $R$ acts trivially, contrary to faithfulness.

(b) Suppose $R$ is a normal $p$-subgroup of $H$. In its action on the underlying set of $V$, all nontrivial orbits have length divisible by $p$. It follows that $|C_V(R)|\equiv |V|\equiv0\pmod p$. As $0\in C_V(R)$, the fixed space has at least $p$ elements. By (a), $R=1$.
\end{proof}

We shall make repeated use of the following observation. Suppose $L=XY$ is an exact product with nilpotent factors, $|X|=s_0\mid s$ and $|Y|=t_0\mid t$. Then $G=L\times C_{s/s_0}\times C_{t/t_0}$ has an exact factorization with factors $X\times C_{s/s_0}\times1$ and $Y\times1\times C_{t/t_0}$ of orders $s,t$, respectively. The factors are nilpotent (and abelian if $X,Y$ are abelian), and $L$ is a quotient of $G$. Hence it suffices to construct counterexamples of smaller factor orders dividing the prescribed ones. We refer to this observation as the enlargement construction.

\begin{lemma}[The action-dimension lemma]\label{dimension}
Let $G=AB$, where $B$ is nilpotent, and let $V=L/K$ be an elementary abelian normal section of $G$ of characteristic $p$. If $x\in B$ is a $q$-element, $q\ne p$, acting nontrivially on $V$, then
\begin{equation}\label{dimineq}
 \ord_q(p)\leq\dim_{\F_p} V-\dim_{\F_p} C_V(x)\leq v_p(|A|).
\end{equation}
\end{lemma}
\begin{proof}
Put $t=\dim V-\dim C_V(x)$. Since $x$ has order prime to $p$, the action of $X:=\langle x\rangle$ on $V$
 is completely reducible. More explicitly, 
averaging the powers of the induced linear transformation gives the $X$-equivariant projection
\[
 E: V\to V, v\mapsto\frac{1}{|x|}\sum_{i=0}^{|x|-1}v^{x^i},
\]
on $V$, where $|x|^{-1}$ is taken in $\F_p$. The image of $E$ is $C_V(x)$, and its kernel is invariant under $x$. Thus $V=C_V(x)\oplus\ker E$ with $\dim\ker E=t$. As $x$ acts nontrivially, its restriction to $\ker E$ has order a positive power of $q$. Hence $q\mid |\GL_t(p)|$, giving $\ord_q(p)\leq t$ by \eqref{GLorder}.

For the second inequality, pass to $\bar G=G/K$. Now $V$ is a normal elementary abelian subgroup of $\bar G$. Let $B_p$ be the Sylow $p$-subgroup of $B$. Since $B$ is nilpotent, $B_p$ commutes with the Sylow $q$-subgroup containing $x$. Consequently the image $\overline{B_p}$ is contained in $C=C_{\bar G}(\bar x)$. Also $\overline{B_p}$ is a Sylow $p$-subgroup of $\bar B$, so $|C|_p\geq |\bar B|_p$.

As $V$ is normal in $\bar G$, the product $VC$ is a subgroup of $\bar G$. By the definition of $C$ and the index formula,
\[
 [VC:C]=[V:V\cap C]=[V:C_V(x)]=p^t.
\]
In particular $p^t\mid [\bar G:C]$. Therefore
\begin{align*}
 p^t&\leq[\bar G:C]_p=\frac{|\bar G|_p}{|C|_p}\leq\frac{|\bar G|_p}{|\bar B|_p}=[\bar G:\bar B]_p\leq |A|_p,
\end{align*}
where the last inequality follows from $\bar G=\bar A\bar B$. This gives $t\leq v_p(|A|)$, as required.
\end{proof}
\begin{proof}[Proof of Theorem~\ref{nilmain}]
Suppose first that \eqref{N1} and \eqref{N2} hold, and let $G=AB$ be an $(m,n)$-dinilpotent group. By the Kegel--Wielandt theorem, $G$ is solvable. Let $V$ be an arbitrary chief factor of $G$, say an elementary abelian $p$-group.

We claim that every element of prime-power order prime to $p$ in either $A$ or $B$ centralizes $V$. Indeed, if a $q$-element $x\in B$ with $q\ne p$ does not centralize $V$, Lemma~\ref{dimension} gives
\[
 \ord_q(p)\leq v_p(m).
\]
In particular $p\mid m$ and $q\mid n$, contrary to \eqref{N1}. Interchanging the roles of the two factors and using \eqref{N2}, we obtain the same assertion for $q$-elements of $A$.

Let $\rho$ denote the conjugation representation of $G$ on $V$, and put $H=\rho(G)$. Since both $A$ and $B$ are direct products of their Sylow subgroups, the claim implies that $\rho(A)$ and $\rho(B)$ are $p$-groups. Also $H=\rho(A)\rho(B)$. It follows from the product formula that $H$ is a $p$-group. As $V$ is a chief factor, $H$ acts faithfully and irreducibly on $V$. Lemma~\ref{fixed}(b), applied with $R=H$, yields $H=1$. Hence $V$ is central. Since $V$ was arbitrary, every chief factor of $G$ is central, and $G$ is nilpotent.

Conversely, suppose that one of \eqref{N1} and \eqref{N2} fails. By symmetry we may assume that there exist distinct primes $p\mid m$ and $q\mid n$ such that $d=\ord_q(p)\leq v_p(m)$. Let $V$ be the additive group of $\F_{p^d}$. By Lemma~\ref{cyclicmodule}, the cyclic group $Q=C_q$ acts faithfully and irreducibly on $V$. Form the semidirect product $L=V\rtimes Q$. Then $V,Q$ are abelian, $L=VQ$ is exact, and the action of $Q$ on $V$ is nontrivial. Thus $L$ is not nilpotent, since in a finite nilpotent group elements of coprime prime-power orders commute.

As $|V|=p^d\mid m$ and $|Q|=q\mid n$, the enlargement construction yields an exact product
\[
 G=(V\rtimes Q)\times C_{m/p^d}\times C_{n/q},
\]
with abelian factors of orders $m,n$. The quotient $L$ shows that $G$ is not nilpotent. This proves necessity and completes the proof.
\end{proof}

\begin{corollary}\label{nilabelian}
The criterion in Theorem~\ref{nilmain} remains valid if we restrict to exact products, even if both factors are further required to be abelian.
\end{corollary}
\begin{proof}
This follows from the necessity proof, in which the counterexamples are exact products with abelian factors.
\end{proof}

\section{Two kinds of nonsupersolvable products}\label{witnesssection}
We now turn to the supersolvability problem. To construct a nonsupersolvable group it suffices to find a minimal normal subgroup of order $p^d$ with $d>1$. We give two constructions of the form $V\rtimes Q$, where $Q$ acts irreducibly on $V=C_p^d$, so that $V$ is minimal normal in the product.
\begin{lemma}[The cyclic obstruction]\label{cyclicbad}
Let $p,q$ be distinct primes and $j\geq1$. If $d=\ord_{q^j}(p)>1$, then there is a nonsupersolvable exact product of an elementary abelian group of order $p^d$ and a cyclic group of order $q^j$.
\end{lemma}
\begin{proof}
Take $V=(\F_{p^d},+)$ and an element $u\in\F_{p^d}^{\times}$ of order $q^j$. By Lemma~\ref{cyclicmodule}(a), $Q=\cyc{x}\cong C_{q^j}$ acts faithfully and irreducibly by $v\mapsto uv$. Put $L=V\rtimes Q$. Then $V$ is a minimal normal subgroup of $L$ of order $p^d$, which is not prime because $d>1$. Thus $L$ is not supersolvable. The required factorization is $L=VQ$.
\end{proof}

The prime-power parameter $j$ cannot in general be omitted. For instance, $\ord_2(3)=1$ but $\ord_4(3)=2$, giving a nonsupersolvable product $C_3^2\rtimes C_4$ even though the involution acts as a scalar.

\begin{lemma}[The nonabelian obstruction]\label{nonabelianbad}
Let $p,q$ be distinct primes with $q\mid p-1$. There is a nonabelian subgroup $Q$ of $\GL_q(p)$ of order $q^3$ acting irreducibly on $V=\F_p^q$. Consequently $V\rtimes Q$ is a nonsupersolvable exact product of nilpotent groups of orders $p^q$ and $q^3$.
\end{lemma}
\begin{proof}
Let $\{e_0,e_1,\ldots,e_{q-1}\}$ be a basis of $V$, with the subscripts taken modulo $q$. Since $q\mid p-1$, there is an element $\zeta\in\F_p^{\times}$ of order $q$. Define three linear transformations $X,Y,Z$ of $V$ by
\[
 Xe_i=e_{i+1},\qquad Ye_i=\zeta^i e_i,\qquad Ze_i=\zeta e_i.
\]
Then $X,Y,Z$ have order $q$, and $Z$ is scalar, so commutes with both $X$ and $Y$. Furthermore
\[
 YXe_i=\zeta^{i+1}e_{i+1}=ZXYe_i,
\]
Thus $YX=ZXY$. In particular $Z\in Q=\cyc{X,Y}$ and $Q$ is nonabelian. Using this relation, every element of $Q$ can be written as $Z^aY^bX^c$ with $0\leq a,b,c<q$. These expressions are distinct: their actions on the basis vectors determine $c$, and then the actions of $Z^aY^b$ on $e_0,e_1$ determine $a,b$. Hence $|Q|=q^3$.

The eigenvalues of $Y$ are distinct and lie in $\F_p$. Every $Y$-invariant subspace is therefore a sum of the eigenlines $\F_p e_i$. Since $X$ permutes the eigenlines transitively, every nonzero subspace invariant under both $X$ and $Y$ equals $V$. Thus $V$ is a minimal normal subgroup of $V\rtimes Q$ of order $p^q$, which is not prime. This proves the assertion.
\end{proof}
For odd $q$, the group $Q$ is extraspecial of order $q^3$. For $q=2$, we have $X^2=Y^2=1$ and $(XY)^2=Z\ne1$, so $Q$ is dihedral of order eight.

\begin{corollary}\label{necessary}
If either \eqref{C} or \eqref{N} holds in one of the orientations $(s,t)=(m,n),(n,m)$, then there exists an exact $(m,n)$-dinilpotent group which is not supersolvable. If \eqref{C} holds, the two factors can be chosen abelian.
\end{corollary}
\begin{proof}
If \eqref{C} holds, take the product in Lemma~\ref{cyclicbad}. Its factor orders $p^d$ and $q^j$ divide $s$ and $t$, respectively. If \eqref{N} holds, take the product in Lemma~\ref{nonabelianbad}, whose factor orders are $p^q$ and $q^3$. In either case use the enlargement construction and, if necessary, interchange the two enlarged factors.
\end{proof}
This establishes necessity in Theorem~\ref{supermain}. The more difficult part is to show that an arbitrary nonsupersolvable product must exhibit one of these two obstructions.
\section{Proof of Theorem~\ref{supermain}}\label{proofsection}\label{affinesection}
To prove sufficiency we need to study the action of a whole group on an elementary abelian chief factor, rather than the actions of individual elements. We recall two results from the theory of finite groups. By a theorem of Huppert (see \cite{Huppert1954,Huppert2025}), a finite group is supersolvable if and only if every maximal subgroup has prime index. Also, a Sylow subgroup corresponding to the largest prime divisor of the order of a supersolvable group is normal. The following result of Robinson and Stonehewer is especially useful in studying a minimal normal subgroup of a dinilpotent group.
\begin{lemma}[{\cite[Theorem 2]{RS2000}}]\label{RSlemma}
Let $G=AB$ be a product of two nilpotent subgroups, and let $V$ be a minimal normal subgroup of $G$. Then at least one of $AV$ and $BV$ is nilpotent.
\end{lemma}
We remark that, although both $A$ and $B$ are nilpotent, nilpotence of either of these larger subgroups
\begin{lemma}[The affine reduction lemma]\label{primitive}
Suppose that an $(m,n)$-dinilpotent group is not supersolvable. Then it has a nonsupersolvable quotient $G=AB$, with $|A|\mid m$ and $|B|\mid n$, such that the following hold:
\begin{enumerate}[label=\rm(\alph*)]
\item $G=V\rtimes H$, where $V$ is a minimal normal subgroup of order $p^d$ for some prime $p$ and $d>1$;
\item $H$ is a supersolvable group acting faithfully and irreducibly on $V$;
\item $C_G(V)=V$.
\end{enumerate}
Here $A$ and $B$ denote the images of the original nilpotent factors.
\end{lemma}
\begin{proof}
Choose a nonsupersolvable quotient of the original group of least order, and denote it by $G$. Thus $G=AB$, and every proper quotient of $G$ is supersolvable. By the Kegel--Wielandt theorem, $G$ is solvable. Since $G$ is not supersolvable, Huppert's theorem gives a maximal subgroup $H$ of $G$ such that $[G:H]$ is not prime.

Let $K=\bigcap_{g\in G}H^g$ be the core of $H$ in $G$, that is, the largest normal subgroup of $G$ contained in $H$. If $K\ne1$, then $G/K$ is supersolvable by the choice of $G$. But $H/K$ is maximal in $G/K$ and its index is $[G:H]$, which is not prime. This contradicts Huppert's theorem. Hence $K=1$.

Now let $V$ be a minimal normal subgroup of $G$. Since $G$ is solvable, $V$ is an elementary abelian $p$-group, say $|V|=p^d$. As $H$ has trivial core, $V$ cannot be contained in $H$. The maximality of $H$ and the normality of $V$ then give $G=VH$. Moreover, $V\cap H$ is normalized by $H$ and, since $V$ is abelian, by $V$. It is therefore normal in $G$. Being contained in $H$, it must be trivial. Consequently $G=V\rtimes H$, with $[G:H]=|V|=p^d$. As this index is not prime, we have $d>1$.

We next consider the action of $H$ on $V$ by conjugation. Any $H$-invariant subgroup of $V$ is also normalized by $V$, so is normal in $G$. The minimality of $V$ implies that the action is irreducible. Also, the kernel $C_H(V)$ is normal in $H$ and centralizes $V$. It is therefore normal in $G$ and contained in $H$. As the core of $H$ is trivial, $C_H(V)=1$. This proves faithfulness. Since $V$ centralizes itself, the equality $C_H(V)=1$ also gives $C_G(V)=V$.

Finally, $H\cong G/V$ is supersolvable by the minimal choice of $G$. This completes the proof.
\end{proof}
\begin{lemma}\label{aff}
With the notation of Lemma~\ref{primitive}, let $\pi:G\to H$ denote the projection with kernel $V$. Then, after interchanging $A,B$ and $m,n$ if necessary, the following hold true:
\begin{enumerate}[label=\rm(\alph*)]
\item $A$ is a $p$-group  and $[H:\pi(B)]$ is a power of $p$.
\item If $q\ne p$ is a prime dividing $|H|$, then $|H|_q$ divides $n$.
\item $B\cap V=1,$ and $ d\leq v_p(m)$.

\end{enumerate}
\end{lemma}
\begin{proof}
By Lemma~\ref{RSlemma}, at least one of $AV$ and $BV$ is nilpotent. Interchanging $A$ and $B$ if necessary, we may suppose that $AV$ is nilpotent. As $V$ is a normal $p$-subgroup of $AV$, it is contained in the Sylow $p$-subgroup of $AV$. The Sylow $q$-subgroups of $AV$, for $q\ne p$, centralize $V$ by nilpotence. Since $C_G(V)=V$, such a Sylow subgroup is trivial. Hence $AV$ is a $p$-group, and so is $A$. Now consider the quotient $H\cong G/V$. We have $ H=\pi(A)\pi(B).$
Since $\pi(A)$ is a $p$-group, the product formula shows that $[H:\pi(B)]$ is a power of $p$. In particular every prime-to-$p$ part of $|H|$ is contained in $|\pi(B)|$. This proves (a) and (b).

 Since $H$ is supersolvable and nontrivial (a trivial group cannot act irreducibly on a space of dimension greater than one), it contains a minimal normal subgroup $R$ of prime order, say $r$. By Lemma~\ref{fixed}(b), $H$ has no nontrivial normal $p$-subgroup. Thus $r\ne p$. We claim that $R\leq\pi(B)$. Indeed $R\pi(B)$ is a subgroup of $H$ and
\[
 [R\pi(B):\pi(B)]=[R:R\cap\pi(B)]\mid [H:\pi(B)].
 \]
The left-hand side divides $r$ and the right-hand side is a power of $p$. Since $r\ne p$, we obtain $R\leq\pi(B)$.

Let $B_r$ be the Sylow $r$-subgroup of $B$. Its image is the Sylow $r$-subgroup of the nilpotent group $\pi(B)$, which contains $R$. On the other hand, $B\cap V$ is a $p$-subgroup of $B$, and so is centralized by $B_r$. The conjugation action on $V$ of any element of $B_r$ agrees with that of its image under $\pi$, because $V$ is abelian. It follows that
$ B\cap V\leq C_V(\pi(B_r))\leq C_V(R).$
By Lemma~\ref{fixed}(a), $C_V(R)=0$, in the additive notation for $V$. Thus $B\cap V=1$.

In particular the restriction of $\pi$ to $B$ is injective, so $|B|=|\pi(B)|$. Therefore
\[
 [G:B]=\frac{|V||H|}{|B|}=p^d[H:\pi(B)].
\]
Since $G=AB$, the index $[G:B]$ divides $|A|$, which in turn divides $m$. Hence $p^d\mid m$, proving (c).
\end{proof}

\begin{lemma}\label{splitcomplement}
Suppose that \eqref{C} fails to occur in either orientation, and that $G=V\rtimes H$ is a quotient as in Lemmas~\ref{primitive} and~\ref{aff}. Then $p\nmid|H|$, $H$ is nilpotent, $|H|\mid n$, and for every prime $q\mid |H|$ the following hold:
\begin{enumerate}[label=\rm(\alph*)]
\item $q\mid p-1$;
\item every $q$-element of $H$ is diagonalizable over $\F_p$.
\end{enumerate}
\end{lemma}
\begin{proof}
Suppose first that some prime $q>p$ divides $|H|$. By Lemma~\ref{aff}, $q\mid n$. Since $H\leq\GL_d(p)$, we have $\ord_q(p)\leq d$ by \eqref{GLorder}. Moreover, as $q>p$, the prime $q$ cannot divide $p-1$, so $\ord_q(p)>1$. In view of $d\leq v_p(m)$, we obtain
\[
 q\mid n,\qquad 1<\ord_q(p)\leq d\leq v_p(m),
\]
which is precisely \eqref{C} with $j=1$, a contradiction. Hence all prime divisors of $|H|$ are at most $p$.

If $p\mid |H|$, then $p$ is the largest prime divisor of $|H|$. As $H$ is supersolvable, the above result on supersolvable groups gives a nontrivial normal Sylow $p$-subgroup of $H$, contrary to Lemma~\ref{fixed}(b). Therefore $p\nmid |H|$. Since $H=\pi(A)\pi(B)$ and $\pi(A)$ is a $p$-group, it follows that $\pi(A)=1$ and $H=\pi(B)$. Hence $H$ is nilpotent and $|H|\mid n$. Moreover, $A\leq V$ and $B\cap V=1$. Since $|B|=|H|$ and $G=AB$, we have $A=V$; thus this quotient is itself an exact affine product.

(a) Let $q$ be a prime divisor of $|H|$. Then $q\ne p$, $q\mid n$ and $\ord_q(p)\leq d\leq v_p(m)$ by \eqref{GLorder}. Since \eqref{C} does not occur, the only possibility is $\ord_q(p)=1$, that is, $q\mid p-1$.

(b) Let $x\in H$ be a $q$-element, and suppose that some eigenvalue $u$ of $x$ does not belong to $\F_p$. If $x$ has order $q^e$, then $u^{q^e}=1$, so the order of $u$ is $q^j$ for some $1\leq j\leq e$. By Lemma~\ref{cyclicmodule}(b), $1<\ord_{q^j}(p)\leq d$. Also $q^j\mid |H|\mid n$. Thus \eqref{C} occurs, again a contradiction. Therefore all eigenvalues of $x$ lie in $\F_p$. Since $q\ne p$, $x$ is semisimple, and hence is diagonalizable over $\F_p$.
\end{proof}

\begin{lemma}\label{smallrank}
Let $p,q$ be distinct primes with $q\mid p-1$. If $a<q$, every $q$-subgroup of $\GL_a(p)$ is abelian.
\end{lemma}
\begin{proof}
Write $(p-1)_q=q^b$ for the $q$-part of $p-1$. For $1\leq i\leq a<q$ we have
\[
 \frac{p^i-1}{p-1}=1+p+\cdots+p^{i-1}\equiv i\not\equiv0\pmod q.
\]
Consequently $(p^i-1)_q=(p-1)_q=q^b$ for each such $i$. It follows from \eqref{GLorder} that $|\GL_a(p)|_q=q^{ab}$. The diagonal subgroup of $\GL_a(p)$ is isomorphic to $(\F_p^{\times})^a$, and contains a subgroup isomorphic to $(C_{q^b})^a$ of order $q^{ab}$. This is an abelian Sylow $q$-subgroup of $\GL_a(p)$. Since every $q$-subgroup is contained in a conjugate of a Sylow $q$-subgroup, the assertion follows.
\end{proof}
In view of Lemma~\ref{nonabelianbad}, the bound $a<q$ in Lemma~\ref{smallrank} is best possible. This is the reason for the exponent $q$ of $p$ in condition \eqref{N}.
\begin{proof}[Proof of Theorem~\ref{supermain}]
Necessity has been established in Corollary~\ref{necessary}. For sufficiency, suppose neither \eqref{C} nor \eqref{N} holds in either orientation, and let $G_0$ be an $(m,n)$-dinilpotent group. Suppose, to the contrary, that $G_0$ is not supersolvable. By Lemmas~\ref{primitive} and~\ref{aff}, after interchanging $m,n$ if necessary, we obtain a quotient $G=AB=V\rtimes H$, where $V=\F_p^d$, $H\leq\GL_d(p)$ acts faithfully and irreducibly, and $1<d\leq v_p(m)$.

By Lemma~\ref{splitcomplement}, $H$ is nilpotent, $p\nmid |H|$, and $|H|\mid n$. Moreover, for every prime $q\mid |H|$ we have $q\mid p-1$, and every $q$-element of $H$ is diagonalizable over $\F_p$.

We claim that $H$ cannot be abelian. If it were, the diagonalizable prime-power elements of $H$ would form a commuting family of linear transformations of $V$. Such a family is simultaneously diagonalizable: one decomposes $V$ into the eigenspaces of one transformation and observes that every other transformation preserves these eigenspaces; repeating the argument yields a common eigenbasis. Since the prime-power elements generate $H$, each common eigenline would be invariant under $H$. As $d>1$, this contradicts irreducibility.

Hence $H$ is a nonabelian nilpotent group. It is a direct product of its Sylow subgroups, so at least one Sylow subgroup, say $Q$ for the prime $q$, is nonabelian. A group of order $q$ or $q^2$ is abelian, and hence $q^3\mid |Q|\mid n$. Also $q\mid p-1$ by Lemma~\ref{splitcomplement}(a). If $d<q$, Lemma~\ref{smallrank} would imply that $Q$, being a $q$-subgroup of $\GL_d(p)$, is abelian. Therefore $q\leq d\leq v_p(m)$. We have obtained
\[
 q\mid p-1,\qquad p^q\mid m,\qquad q^3\mid n,
\]
which is condition \eqref{N}. This contradiction completes the proof.
\end{proof}

\begin{corollary}\label{abelian}
Let $m,n$ be positive integers. Every product of abelian subgroups of orders $m,n$ is supersolvable if and only if \eqref{C} does not occur in either orientation. The same characterization holds for exact products.
\end{corollary}
\begin{proof}
If \eqref{C} occurs, the construction in Lemma~\ref{cyclicbad}, followed by enlargement, gives a nonsupersolvable exact product with abelian factors of orders $m,n$.

Conversely, suppose \eqref{C} does not occur and $G_0=AB$ is a nonsupersolvable product with abelian factors of orders $m,n$. Apply Lemmas~\ref{primitive},~\ref{aff} and~\ref{splitcomplement} to this product. In the resulting quotient, the complement $H=\pi(B)$ is abelian, since it is a homomorphic image of the second factor. As shown in the proof of Theorem~\ref{supermain}, the simultaneous diagonalizability of its prime-power elements contradicts irreducibility on a space of dimension $d>1$. This completes the proof.
\end{proof}
The two obstructions in Theorem~\ref{supermain} thus have rather different roles. Condition \eqref{C} can occur even for abelian factors; condition \eqref{N} is the additional obstruction arising from the nonabelian structure of the nilpotent factors.

\section{The density of universal pairs}\label{densitysection}
Having obtained the arithmetic characterizations of universal nilpotence and universal supersolvability, it is natural to consider the proportion of pairs for which each property is forced. For $E\subseteq\N^2$, its \emph{rectangular density}, if it exists, is defined by
\[
 \dens(E)=\lim_{\min(x,y)\to\infty}
 \frac{\#\{(m,n)\in E:m\leq x,\ n\leq y\}}{xy}.
\]
Here $x$ and $y$ tend to infinity independently.

\begin{theorem}\label{zero}
The rectangular density of $\UN$ is zero.
\end{theorem}
\begin{proof}
Fix a prime $q$. If $q\mid n$ and $(m,n)\in\UN$, then by Theorem~\ref{nilmain}, $m$ has no prime divisor $p\equiv1\pmod q$. The number $E_q(x)$ of such integers $m\leq x$ is $o(x)$. Indeed, for any finite set $P$ of primes congruent to $1$ modulo $q$, the upper density of these integers is at most $\prod_{p\in P}(1-1/p)$, by the Chinese remainder theorem. The sum of reciprocals of primes in the residue class $1$ modulo $q$ diverges (see \cite{Davenport2000}), so the upper density is zero.

Now fix $z\geq2$. The number of pairs $(m,n)\in\UN$ with $m\leq x$, $n\leq y$ and $q\mid n$ for some prime $q\leq z$ is at most $\sum_{q\leq z}E_q(x)\lfloor y/q\rfloor=o(xy)$. The remaining pairs have $n$ divisible by no prime $q\leq z$. Hence the upper rectangular density of $\UN$ is at most $\prod_{q\leq z}(1-1/q)$. Letting $z\to\infty$ gives the assertion.
\end{proof}

In contrast, every pair of squarefree integers belongs to $\US$ by Theorem~\ref{supermain}, so the lower rectangular density of $\US$ is positive. We shall show that the density exists and give a convergent series for it.

\subsection{Powerful parts and local restrictions}
A positive integer $h$ is called \emph{powerful} if $p^2\mid h$ for every prime $p\mid h$. Denote the set of powerful integers by $\mathcal H$, including $1$. For any positive integer $s$, define its powerful part by
\[
 h(s)=\prod_{v_p(s)\geq2}p^{v_p(s)}.
\]
Then $s=h(s)u$, where $u$ is squarefree and $\gcd(u,h(s))=1$. Since both obstructions in Theorem~\ref{supermain} require a valuation at least two in the coordinate supplying the elementary abelian group, the restrictions imposed by $s$ on the opposite coordinate $t$ depend only on $h(s)$.

For $h\in\mathcal H$ and a prime $q$, define $b_h(q)$ as the minimum of the following values, taken over all $p^a\parallel h$ with $p\ne q$ (the empty minimum is $\infty$):
\begin{enumerate}[label=\rm(\roman*)]
\item $v_q(p-1)+1$, if $v_q(p^i-1)>v_q(p-1)$ for some $2\leq i\leq a$;
\item $3$, if $q\mid p-1$ and $q\leq a$.
\end{enumerate}
Only finitely many $q$ have $b_h(q)<\infty$. The two rules come from \eqref{C} and \eqref{N}, respectively. Indeed, the inequality $1<\ord_{q^j}(p)\leq a$ means that $q^j\nmid p-1$ but $q^j\mid p^i-1$ for some $2\leq i\leq a$. If such a $j$ exists, the smallest one is $v_q(p-1)+1$. The nonabelian obstruction requires $q\mid p-1$, $q\leq a$ and $q^3\mid t$. Thus neither obstruction occurs in the orientation $(s,t)$ if and only if
\begin{equation}\label{thresholdcondition}
 v_q(t)<b_{h(s)}(q)\quad\text{for all primes }q\text{ with }b_{h(s)}(q)<\infty.
\end{equation}
For example, the only finite threshold for $h=4$ is $b_4(3)=1$, while for $h=17^2$ the cyclic rule gives the threshold $5$ at $2$, which the nonabelian rule reduces to $3$.

\subsection{The density series}
For $h\in\mathcal H$, put
\begin{equation}\label{weight}
 w(h)=\frac1{\zeta(2)h}\prod_{p\mid h}\frac{p}{p+1}.
\end{equation}
The set of integers $s$ with $h(s)=h$ has natural density $w(h)$. In fact, the local requirements are $v_p(s)=a$ if $p^a\parallel h$, and $v_p(s)\leq1$ otherwise. By the Chinese remainder theorem the finite collections of these conditions have densities given by products of the local densities. The additional restrictions at primes $p>z$ exclude a proportion at most $\sum_{p>z}p^{-2}$, uniformly in the counting bound. Thus passage to the infinite product is justified, and the density is
\[
 \prod_{p^a\parallel h}\frac{1-1/p}{p^a}\prod_{p\nmid h}(1-p^{-2})=w(h).
\]
If, in addition, we require $q\nmid s$ for every member of a finite set $Q$ of primes not dividing $h$, the density is multiplied by $\prod_{q\in Q}q/(q+1)$. Moreover,
\begin{equation}\label{mass}
 \sum_{h\in\mathcal H}w(h)=\frac1{\zeta(2)}\prod_p\left(1+\frac{p}{p+1}\sum_{a\geq2}p^{-a}\right)=1.
\end{equation}

For $h,k\in\mathcal H$, let $J(h,k)=1$ if
\begin{equation}\label{Jdef}
 q^{\max(2,b_h(q))}\nmid k\quad\text{whenever }b_h(q)<\infty,
\end{equation}
and let $J(h,k)=0$ otherwise. Define also
\begin{equation}\label{udef}
 u(h)=w(h)\prod_{b_h(q)=1}\frac{q}{q+1}.
\end{equation}
\begin{lemma}\label{fiberpair}
For fixed $h,k\in\mathcal H$, the set of pairs $(m,n)\in\US$ with $h(m)=h$ and $h(n)=k$ has rectangular density $J(h,k)J(k,h)u(h)u(k)$.
\end{lemma}
\begin{proof}
Consider first the restrictions on $n$ imposed by $h$. By \eqref{thresholdcondition}, we require $v_q(n)<b_h(q)$ for all finite thresholds. If $b_h(q)\geq2$, this is equivalent to $q^{b_h(q)}\nmid k$. If $b_h(q)=1$, we require $q\nmid k$ and $q$ not to divide the squarefree factor of $n$. Thus if $J(h,k)=0$, no pair with the given powerful parts satisfies the forward restrictions. If $J(h,k)=1$, the permissible $n$ with powerful part $k$ have density $w(k)\prod_{b_h(q)=1}q/(q+1)$ by the preceding calculation. The reverse restrictions give the corresponding density for $m$ upon interchanging $h,k$. These are separate conditions on $m$ and $n$, so their densities multiply in independently expanding rectangles. This proves the assertion.
\end{proof}

\begin{theorem}\label{positive}
The set $\US$ has positive rectangular density $D$, where
\begin{equation}\label{Dformula}
 D=\sum_{h,k\in\mathcal H}J(h,k)J(k,h)u(h)u(k).
\end{equation}
For $T\geq1$, let $D_T$ be the sum restricted to $h,k\leq T$ and put $W_T=\sum_{h\in\mathcal H,\ h\leq T}w(h)$. Then
\begin{equation}\label{trunc}
 D_T\leq D\leq D_T+1-W_T^2.
\end{equation}
\end{theorem}
\begin{proof}
For each $T$, Lemma~\ref{fiberpair} gives the density $D_T$ of the pairs in $\US$ with both powerful parts at most $T$. The density of all pairs with this restriction is $W_T^2$. Therefore the lower and upper rectangular densities of $\US$ lie between $D_T$ and $D_T+1-W_T^2$. By \eqref{mass}, $W_T\to1$. Since $D_T$ is nondecreasing and bounded by one, the density exists, equals the absolutely convergent series \eqref{Dformula}, and satisfies \eqref{trunc}. The term with $h=k=1$ gives $D\geq1/\zeta(2)^2>0$.
\end{proof}
The error bound in \eqref{trunc} is effective. Indeed, every powerful integer has a unique representation $h=a^2b^3$ with $b$ squarefree. Hence the number of powerful integers up to $t$ is at most $\zeta(3/2)\sqrt t$. By partial summation, $\sum_{h\in\mathcal H,\ h>T}1/h\leq2\zeta(3/2)/\sqrt T$. Using $w(h)\leq1/(\zeta(2)h)$, we obtain
\[
 0\leq D-D_T\leq1-W_T^2\leq\frac{4\zeta(3/2)}{\zeta(2)\sqrt T}.
\]

\subsection{Numerical evaluation}
We give a certified enclosure for $D$. Put $S=10^9$ and $c=60792710185/10^{11}$. By Machin's identity and the alternating series for $\arctan$, one has $0<1/\zeta(2)-c<10^{-11}$ (24 terms of each series suffice). Let $w_c(h),u_c(h)$ be the rational weights obtained from \eqref{weight} and \eqref{udef} by replacing $1/\zeta(2)$ by $c$, and put $M_h=\lfloor Sw_c(h)\rfloor$ and $U_h=\lfloor Su_c(h)\rfloor$. With all the sums over powerful integers, write
\[
 K_T=\#\{h\in\mathcal H:h\leq T\},\quad M=\sum_{h\leq T}M_h,
 \qquad L=\sum_{h,k\leq T}J(h,k)J(k,h)U_hU_k.
\]
Then $M/S\leq W_T$ and $L/S^2\leq D_T$. As $u_c(h)=c\zeta(2)u(h)$ and $\sum_hu(h)\leq1$, the sum of the differences $u(h)-U_h/S$ for $h\leq T$ is at most $1-c\zeta(2)+K_T/S$. Subtracting the products in the two sums for $D_T$ and $L/S^2$ gives $D_T-L/S^2\leq2(1-c\zeta(2)+K_T/S)$. It follows from \eqref{trunc} that
\begin{equation}\label{certified}
 \frac{L}{S^2}\leq D\leq\frac{L}{S^2}+1-\left(\frac MS\right)^2+\frac{2K_T}{S}+10^{-10}.
\end{equation}
For $T=10^7$, enumeration of $h=a^2b^3\leq T$ with $b$ squarefree, computation of the thresholds by factoring $p^i-1$, and testing \eqref{Jdef} in both directions give the following integer values:
\begin{center}
\begin{tabular}{@{}rrr@{}}
\toprule
$K_T$ & $M$ & $L$\\
\midrule
6553 & 999737036 & 759909555070441196\\
\bottomrule
\end{tabular}
\end{center}
The accompanying program \texttt{kegel\_wielandt\_density.py} implements this computation using exact rational weights and integer summation. Substituting these values in \eqref{certified}, we obtain
\[
 0.75990<D<0.76045.
\]
In particular, by Theorems~\ref{zero} and~\ref{positive}, the set $\US\setminus\UN$ has rectangular density $D$. The set of pairs admitting a nonsupersolvable exact product has density $1-D$ by Corollary~\ref{necessary} and Theorem~\ref{supermain}. Thus for a positive proportion of pairs the Kegel--Wielandt conclusion can always be strengthened to supersolvability, but cannot always be strengthened to nilpotence.

\section{Further remarks}
For distinct primes $p,q$, the number $d=\ord_{q^j}(p)$ is not only the dimension of a faithful irreducible $\F_pC_{q^j}$-module, but also the residue degree of $p$ in the cyclotomic extension $\mathbb Q(\zeta_{q^j})/\mathbb Q$. This gives a natural interpretation of the cyclic obstructions in terms of prime splitting. In particular, if $q$ is a fixed prime and $p>q$ is prime, then $(p,q)\notin\UN$ if and only if $p\equiv1\pmod q$.

Let $N(x,y)=\#\{(m,n)\in\UN:m\leq x,\ n\leq y\}$. By Theorem~\ref{zero}, $N(x,y)=o(xy)$ as $\min(x,y)\to\infty$. It would be interesting to determine the asymptotic behaviour of $N(x,x)$, and more generally of $N(x,y)$. This may be regarded as a two-variable analogue of the classical counting problems for cyclic and nilpotent numbers (see \cite{Pollack2022,Just2023,PS2000}). We leave the detailed investigation of these arithmetic questions for future work.

\section*{Declaration of AI Use}
OpenAI ChatGPT was used as an auxiliary tool in organizing derivation steps, identifying number-theoretic tools, writing verification scripts, and assisting with LaTeX organization and language editing. The author takes full responsibility for the content of the article. No AI system is listed as an author or co-author.

\end{document}